\documentclass[12pt,reqno]{amsart}
\usepackage{amssymb,amsmath,amsthm,newlfont,enumerate}

\usepackage{a4wide}
\usepackage{graphicx}
\usepackage{color}
\newtheorem{theo}{Theorem}[section]
\newtheorem{prop}[theo]{Proposition}
\newtheorem{cor}[theo]{Corollary}

\newtheorem{lem}[theo]{Lemma}
\newtheorem{rem}[theo]{Remark}

\begin{document}
\title[Hankel operators]{Behavior of singular values of Hankel operators with smooth symbols on standard Bergman spaces}

 \author{O. EL-Fallah}
 \address{O. El-Fallah, Mohammed V University in Rabat, Faculty of Sciences,  Laboratory of Mathematical Analysis and Applications, B.P. 1014 Rabat, Morocco}
 \email{o.elfallah@um5r.ac.ma; om.elfallah@gmail.com}

\author{H. Mahzouli}
\address{H. Mahzouli, Mohammed V University in Rabat, Faculty of Sciences, Laboratory of Mathematical Analysis and Applications, B.P. 1014 Rabat, Morocco}
\email{h.mahzouli@um5r.ac.ma}

 \author{I. Marrhich}
 \address{I. Marrhich, Laboratoire d'Analyse Mathématique, Algèbre et Applications (LAM2A), Faculty of sciences Ain-Chock, Hassan II University of Casablanca, B.P 5366 Maarif, Casablanca, Morocco}
 \email{ibrahim.marrhich@univh2c.ma; brahim.marrhich@gmail.com}

	\address{}
	

	\begin{abstract}
	In this paper, we establish exact asymptotics for the singular values of Hankel operators with smooth symbols on standard weighted Bergman spaces. We show that, for a symbol $b$, the decay rate of the singular values is determined by the order of vanishing of $\bar{\partial}b$ at the boundary, and we provide an explicit formula for the asymptotic constant.
	\end{abstract}
	\maketitle
	\date{}


\begin{center}
	\section{Introduction}
\end{center}
Let $\text{Hol}(\mathbb{D})$ be the space of all holomorphic functions on the open unit disk $\mathbb{D}$ of the complex plane $\mathbb{C}$ and let $dA$ denote the normalized Lebesgue area measure on $\mathbb{D}$. For $\gamma>-1$, the standard Bergman space $A^2 _{\gamma } (\mathbb{D} )$ is defined as follows:
\[
A^2_\gamma  = \{
f\in {Hol}(\mathbb D):
\|f\|_\gamma^2
:=
(\gamma+1)
\int_{\mathbb D}
|f(z)|^2(1-|z|^2)^\gamma dA(z)
<\infty
\}.
\] 
Notice that the sequence 
$e_n (z):= \frac{z^n}{\|z^n\|_\gamma};\, n\geq 0$,
is an orthonormal basis of $A^2_\gamma $. Here
\[
\|z^n\|_\gamma^2=\frac{\Gamma(n+1) \Gamma(\gamma+2)}{\Gamma(n+\gamma+2)}
\sim
\frac{\Gamma(\gamma+2)}{n^{\gamma+1}
}.
\]
$A^2_\gamma $ is a reproducing kernel Hilbert space. The reproducing kernel of $A^2_\gamma$ is
\[
K_\gamma(z,w)
= \frac{1}{(1-z\overline w)^{\gamma+2}},
\qquad z,w\in\mathbb D.
\]

The orthogonal projection from $L^2_\gamma$, the Hilbert space of all measurable functions $f$ on $\mathbb{D}$ such that
$$
\| f \| _{L^2_\gamma } := \left ( \displaystyle (\gamma+1)
\int_{\mathbb D}
|f(z)|^2(1-|z|^2)^\gamma dA(z) \right)
^{\frac{1}{2}}<\infty, 
$$
onto $A^2_\gamma $ will be denoted by $P_\gamma$. Given a function $b\in L^2_\gamma $, the Hankel operator $H_b$ is initially defined on analytic polynomials by  
$$
H_b f:= bf-P_\gamma(bf),\quad f\in \mathbb{C}[z].
$$ 
Whenever it admits a bounded extension  on $A^2_{\gamma }$, we denote this extension by the same symbol, $H_b: A^2_\gamma \to L^2_\gamma \ominus A^2_\gamma$.
The integral form of the Hankel operator $H_b$ on $A^2_\gamma$ is as follows:
$$
(H_b f)(z)=(\gamma +1)\int_\mathbb{D} (b(z)-b(w))f(w)K_\gamma(z,w)(1-|w|^2)^\gamma dA(w),\quad f\in A^2_{\gamma },\mbox{ }z\in\mathbb{D}.
$$
Equivalently,
$$
(H_b f)(z)=\int_\mathbb{D}
\frac{b(z)-b(w)}{(1-z\overline w)^{\gamma+2}} f(w)dA_\gamma(w),\quad f\in A^2_\gamma,\mbox{ }z\in\mathbb{D}.
$$
Here and throughout, $dA_\gamma(z):=(\gamma+1)(1-|z|^2)^\gamma dA(z)$. 

For a compact operator $T: \mathcal H_1 \to \mathcal H_2$, where $\mathcal H_1$ and $\mathcal H_2$ are two separable Hilbert spaces, let $(s_n(T))$ be the sequence of its singular values 
(recall that $s_n(T)$ is the square root of the $n^{\mbox{\it th}}$ eigenvalue of the operator $T^\ast T$). 
For $p>0$, the Schatten class $\mathcal S_p(\mathcal H)$ consists of all
compact operators $T$ such that $
\sum_{n=1}^{\infty}s_n(T)^p<\infty$.\\
Several authors have obtained necessary and
sufficient conditions for the boundedness,
compactness, or membership of $H_b$ in the Schatten
classes $S_p$ on various weighted Bergman spaces.\\
In \cite{Lue2}, Luecking characterizes the symbols $b\in L^2(\mathbb{D})$ for which the Hankel operator $H_b$ is bounded, compact, or belongs to $S_p$, $p\geq 1$, on the classical Bergman space $A^2:=A^2_0$.  
In \cite{LR2}, P. Lin and R. Rochberg studied the boundedness and compactness of $H_b$ on the weighted Bergman spaces $A^2_\varphi$ with exponential-type weights $e^{-2\varphi}$ (for a certain class of subharmonic functions $\varphi$ on $\mathbb{D}$, called Oleinik-Perel'man weights).
Later, in \cite{LR}, the same authors
gave necessary and sufficient conditions on $b$ such that the Hankel operator $H_b$ belongs to a Schatten ideal $S_p(A^2_\varphi)$, $p\geq 1$.   
The corresponding conditions for boundedness, compactness and membership in Schatten ideals for the Hankel operators $H_b$ on the standard Bergman space $A^2_\gamma$, for all $\gamma>-1$, were obtained by J. Pau in \cite{Pau2013}.

\noindent To refine these results, many authors have studied the behavior of the singular values of the operator $H_b$. 
In this context, 
M. Bourass, O. El-Fallah, I. Marrhich and H. Naqos obtained in \cite{BEMN} asymptotic results for Hankel operators with anti-analytic symbols on a broad class of weighted Bergman spaces. Their results express singular-value behavior in terms of quantities associated with the derivative of the symbol and the geometry of the underlying weight. In the radial case, they also identified critical decay phenomena and obtained explicit asymptotic formulas under suitable Hardy-space assumptions.
Recently, the results in \cite{BEMN} have been extended to Hankel operators with general symbols by Z. Fan, X. Wang and Z. Zeng in \cite{FAN2026}. 
 
 In the present work, we focus on Hankel operators with smooth symbols acting on the standard weighted Bergman spaces. In contrast to the case of nonconstant anti-analytic symbols, for which the singular values cannot decay faster than $1/n$, general symbols may give rise to arbitrarily fast polynomial decay. Our aim is to understand how this decay is related to the behavior of $\bar{\partial}b$ near the boundary and to obtain exact asymptotic formulas for the singular values.

We recall the following results (see \cite{Lue2, Pau2013}).
\begin{itemize}
	\item $H_b$ is bounded (resp. compact) on $A^2_\gamma$ if and only if 
	$b=b_1+b_2$, where $b_2\in\mathcal{C}^1(\mathbb{D})$ and satisfies $(1-|z|^2)|\overline{\partial}b_2| =O(1)$ (resp. $o(1)$, as $|z|\to 1$) and $b_1$ is such that 
	$$
	G_r^2(z):= \frac{1}{(1-|z|^2)^2} \int_{D(z, r(1-|z|))} |b_1|^2 dA
	$$
	is bounded on $\mathbb{D}$ (resp. $G_r =o(1)$, as $|z|\to 1$) for some sufficiently small $r\in(0,1)$. 
	\item For $p\ge 1$, $H_b$ belongs to $S_p (A^2_\gamma)$ if and only if 
	$b=b_1+b_2$, with $b_2\in\mathcal{C}^1(\mathbb{D})$ and such that, for some sufficiently small $r\in(0,1)$,
	 the function $G_r$ and the function $H_r$ defined by
	$$
	  F_r^2(z)= \int_{D(z, r(1-|z|))} |\overline{\partial}b_2|^2 dA
	$$
	belong to $L^p\left( \mathbb{D}, dA(z)/(1-|z|^2)^2\right) $.
\end{itemize}
For the classical Bergman space $A^2$, M. Dostanić \cite{Dostanic} has shown that if
$b$ is analytic in some neighborhood of $\mathbb{D}$, then
$
s_n(H_{\overline{b}})\sim \frac{\|b^\prime\|_{H^1}}{n}.
$
This result was improved by M. Bourass, O. El-Fallah, I. Marrhich and H. Naqos
in \cite{BEMN}. They proved that
$$
s_n(H_{\overline{b}})\sim \frac{\sqrt{\gamma +1}}{n+1} \|b^\prime\|_{H^1},
$$
whenever $b^\prime\in H^1$.\\

\noindent Assume that $b\in C^\infty(\overline{\mathbb D})$ and let  $N\in\mathbb N$. 
Then, by applying Lemma \ref{lem:har} below to $\overline\partial b$,
 there exist functions
$
h_0,\ldots,h_N$ in $C^\infty(\overline{\mathbb D})
$
which are harmonic in $\mathbb D$ such that
$$
\overline\partial b(z) = \sum_{j=0}^{N}
(1-|z|^2)^j h_j(z)
+
O\bigl((1-|z|^2)^{N+1}\bigr),\quad z\in\mathbb {D}.
$$
In the sequel, let
\begin{equation}\label{p}
p(b):=\inf\{j\ge 0:\quad h_j \not\equiv 0 \mbox{ in } \partial\mathbb{D}
\},
\end{equation}
with the convention that $\inf \emptyset = \infty$.
We denote $p(b)$ simply by $p$.
In the case $p<\infty$, we have
\begin{equation*}
	\label{eq:dbar-decomposition}
	\overline{\partial}b(z)
	=(1-|z|^2)^p h_p(z)
	+
	(1-|z|^2)^{p+1}g(z),
	\quad z\in\mathbb D,
\end{equation*}
where
$
h_p $ is a harmonic function  on $\mathbb{D}$ and $g\in C^\infty(\overline{\mathbb D}).$
 In particular, the boundary function
\begin{equation}\label{h_p}
 h_p(\eta)
:=
 \lim_{r\to1^-}
 \frac{\overline{\partial}b(r\eta)}
 {(1-r^2)^p},
 \qquad \eta\in\partial\mathbb{D},
\end{equation}
 exists and is continuous.\\
In the case $p=\infty$, we have for each $q\geq 1$, $ s_n(H_b) =O(1/n^q)$. It can be seen easily from the fact that $\overline{\partial} b$ can be written $\overline{\partial} b = (1-|z|^2)^qg_q$, where $g_q $ is a bounded function (see Section 2). Throughout this paper we will suppose that $p<\infty$.\\
Our main result in this paper is the following theorem. 
\begin{theo}
	\label{main-theorem}
	Let
	$b\in C^\infty\left( \overline{\mathbb D}\right) $ such that $p<\infty$.
Then the singular values of the Hankel operator $H_b$ on
	$A^2_\gamma $ satisfy
	$$
	s_n(H_b)
	\sim
	C_{\gamma,p}
	\|h_p\|_{L^{1/{(p+1)}}(\partial\mathbb D)}
	n^{-(p+1)},
	\qquad n\to\infty.
	$$
	Here 
	$$
	C_{\gamma,p}^2
	=
	\frac{1}{(p+1)^2}
	\left[
	\frac{\Gamma(2p+\gamma+3)}
	{\Gamma(\gamma+1)}
	-
	\frac{\Gamma(p+\gamma+2)^2}
	{\Gamma(\gamma+1)^2}
	\right].
	$$
\end{theo}
\noindent The smoothness assumption on $b$ can be considerably weakened (see Remark \ref{R} at the end of the paper).\\
\noindent The main feature of this result is that the asymptotic behavior of the singular values is entirely determined by the boundary behavior of $\bar{\partial}b$. More precisely, the order of vanishing of $\bar{\partial}b$ at the boundary determines the rate of decay of the singular values, while the first nonzero term in its boundary expansion determines the asymptotic constant. In particular, the behavior of the symbol in the interior of the disk does not affect the leading asymptotic term.\\
\noindent In the case of the classical Bergman space ($\gamma=0$), the conclusion of Theorem \ref{main-theorem} for $p=0$ can also be derived from the principal symbol computation of Engliš and Rochberg \cite{ER}, combined with the Weyl law for pseudodifferential operators of negative order.\\
\noindent Our approach consists in decomposing the Hankel operator into a principal part, whose singular value asymptotics can be explicitly determined, and a remainder whose singular values decay at a strictly faster rate. The analysis of the remainder relies on finite difference identities and explicit estimates for a family of auxiliary integral operators, while the principal part is treated by means of asymptotic spectral localization. An important feature of our approach is that it can be adapted to more general radial weights. In a companion paper \cite{EMMweight}, we establish exact singular-value asymptotics for Hankel operators on a class of radially weighted Bergman spaces, including weights with rapid decay at the boundary. In this more general setting, the rate of decay of the singular values is determined by both the order of vanishing of \(\bar\partial b\) at the boundary and the asymptotic behavior of the ratios of successive moments of the weight.\\


The paper is organized as follows. 
Section 2 is devoted to the decomposition of the symbol and to the construction of the principal part of the Hankel operator with a smooth symbol. 
Section 3  contains the explicit computation and estimates of singular values of elementary operators.
In Section 4, we give asymptotic estimates of the singular values of the principal part of the Hankel operator. 
Section 5 is devoted to the proof of our main theorem. 
  
 Throughout the paper, the notation $A \lesssim B$ means that there is a constant $c$ independent of the relevant variables such that $A \leq c B$. We write $A \asymp B$ if both $A \lesssim B$ and $B \lesssim A$.



\begin{center}
	\section{Decomposition of the Hankel operator $H_b$}
\label{sec:decomposition}
\end{center}

In what follows, for $\alpha=(\alpha_1,\alpha_2)$ and $\beta=(\beta_1,\beta_2)$ in $\mathbb{N}^2$, let
$$
|\alpha|=\alpha_1+\alpha_2, \quad \alpha!=\alpha_1!\alpha_2!,\quad
C^\alpha _\beta = C^{\alpha_1}_{\beta_1} C^{\alpha_2}_{\beta_2},\quad \tilde{\alpha}=(\alpha_1,\alpha_2 +1),
\quad \partial^\alpha=\partial^{\alpha_1}\, \overline{\partial}^{\alpha_2}
$$
and, for $z\in\mathbb{D}$, let $z^\alpha=z^{\alpha_1} \overline{z}^{\alpha_2}$.

\begin{lem}
	\label{lem:har}
	Let
	$\varphi\in C^\infty\left( \overline{\mathbb{D}}\right) $.
	For every $N\in\mathbb N$, there exist functions
	$
	h_0,\ldots,h_N\in C^\infty\left( \overline{\mathbb{D}}\right)
	$
	which are harmonic in $\mathbb D$ such that
	$$
	\varphi(z) = \sum_{j=0}^{N}
	(1-|z|^2)^j h_j(z)
	+
	O\bigl((1-|z|^2)^{N+1}\bigr), \quad z\in\mathbb {D}.
	$$
\end{lem}

\begin{proof}
	We first observe the following elementary fact. If
	$\psi\in C^\infty(\overline{\mathbb{D}})$ satisfies
	$
	\psi|_{\partial\mathbb D}=0,
	$
	then
	$$
	\psi(z)=(1-|z|^2)g(z),
	\quad z\in\mathbb{D},
	$$
	for some $ g\in C^\infty (\overline{\mathbb{D}})$.	
	Indeed, for $z=re^{i\theta } \in\mathbb{D}$, set
	$F_\theta(s)= \psi (se^{i\theta})$ then 
	$$
	\psi(re^{i\theta})= -(1-r)\displaystyle \int  _0^1F'_\theta(1-(1-r)t)dt. 
	$$
	Let $g$ be the function given by 
	$$
	g(re^{i\theta})= -\frac{1}{1+r}\displaystyle \int _0^1F'_\theta(1-(1-r)t)dt. 
	$$
	Then $ g\in \mathcal{C}^\infty(\mathbb{D})$
	and $$\psi(z)= (1-|z|^2) g(z).$$	
	We now apply this observation recursively. Let
	$
	h_0=\cal{P}\bigl(\varphi|_{\partial\mathbb D}\bigr)
$
	be the Poisson extension of the boundary values of $\varphi$. Then
	$h_0\in C^\infty(\overline{\mathbb D})$ and $h_0$ is harmonic in
	$\mathbb D$. Moreover,
	\[
	\varphi-h_0
	=(1-|z|^2)\varphi _1,
	 \]
	for some $\varphi_1\in C^\infty(\overline{\mathbb D})$.	
	Applying the same argument to $\varphi_1$, we obtain a harmonic function
	$h_1\in C^\infty(\overline{\mathbb D})$ such that
	\[
	\varphi_1-h_1 =
	(1-|z|^2)\varphi_2.
	\]
	Repeating the procedure $N+1$ times yields
	\[
	\varphi(z)
	= \sum_{j=0}^{N}
	(1-|z|^2)^j h_j(z)
	+
	(1-|z|^2)^{N+1}\varphi_{N+1}(z),
	\]
	where $\varphi_{N+1}\in C^\infty(\overline{\mathbb D})$. This proves the result.
\end{proof}

For a nonnegative integer $p$, let 
\begin{equation}\label{up}
 u_p(z) = \begin{cases} 
	\frac{1}{p+1}
	\frac{1-(1-|z|^2)^{p+1}}{z} & \text{if } z\neq 0 \\ 
	0 & \text{if } z = 0 
\end{cases}
\end{equation}
Clearly,
$
 u_p\in C^\infty(\overline{\mathbb D})
$
and a direct computation gives
\begin{equation*}
	\label{eq:dbar-bp}
	\overline{\partial} u_p(z)
	=(1-|z|^2)^p.
\end{equation*}
\begin{prop}
	\label{prop:decomposition}
	Assume that $b\in C^\infty\left( \overline{\mathbb{D}}\right) $ such that $p=p(b)<\infty$,  and let $z\in\mathbb{D}$. Then there exists a function
	$\zeta\mapsto a(z,\zeta)$ which is holomorphic in $\zeta$ and satisfies $a(z,z)=0$, such that
	\begin{align}
		b(z)-b(\zeta)
		&=
		a(z,\zeta)
		+\bigl( u_p(z)- u_p(\zeta)\bigr)h_p(z)+\sum_{|\alpha|\leq p}
		(z-\zeta)^{\widetilde\alpha}
		(1-|z|^2)^{p+1-|\alpha|}
		g_\alpha(z)+\notag\\  
		&+ \sum_{|\alpha|=p+2}
		(z-\zeta)^{\alpha}
		G_\alpha(z,\zeta),
		\label{eq:symbol-decomposition}
	\end{align}
	where
	$g_\alpha\in C^\infty(\overline{\mathbb D})$ for $|\alpha|\leq p$, and $
	G_\alpha\in C^\infty(\overline{\mathbb D}\times\overline{\mathbb D})$ for $|\alpha|=p+2$.
\end{prop}

\begin{proof} 
		By Taylor's formula with respect to the variables
	$\zeta$ and $\overline\zeta$, up to order $p+1$, we have
	\begin{align*}
		b(\zeta)-b(z)
		=
		\sum_{0<|\alpha|\leq p+1}
		\frac{(\zeta-z)^{\alpha}}{\alpha!}
		\partial^\alpha b(z)
		+\sum_{|\alpha|=p+2}
		(\zeta-z)^{\alpha}
		G_{\alpha,b}(z,\zeta),
	\end{align*}
	where $
	G_{\alpha,b}
	\in
	C^\infty(\overline{\mathbb D}\times\overline{\mathbb D}).
	$	
	In the first sum, we separate the purely holomorphic derivatives from the
	derivatives containing $\overline\partial b$:
	\[
	\sum_{0<|\alpha|\leq p+1}
	\frac{(\zeta-z)^{\alpha}}{\alpha!}
	\partial^\alpha b(z)
	= a_b(z,\zeta)
	+
	\sum_{|\alpha|\leq p}
	\frac{(\zeta-z)^{\tilde\alpha}}{\tilde\alpha!}
	\partial^\alpha\overline\partial b(z),
	\]
	where
	 $\zeta\mapsto a_b(z,\zeta)$ is a holomorphic polynomial satisfying
	$a_b(z,z)=0$. 
	By Lemma \ref{lem:har},
 there exist functions
$
h_p,\, g$ in $C^\infty(\overline{\mathbb D})
$
with $h_p$ harmonic in $\mathbb D$ and such that
$$
\overline\partial b(z) =
(1-|z|^2)^p h_p(z)
+
(1-|z|^2)^{p+1}g(z),\quad z\in\mathbb {D}.
$$

	Now, by the elementary fact that
	$
	\partial^\alpha(1-|z|^2)^p
	=
	(1-|z|^2)^{p-|\alpha| }q_\alpha(z,\overline z),$ $|\alpha|\leq p,
	$
	with $q_\alpha$ a polynomial, 
	 we have	
	$$
	\partial^\alpha\overline\partial b(z)
	=
	\partial^\alpha\bigl((1-|z|^2)^p\bigr)h_p(z)
	+
	(1-|z|^2)^{p+1-|\alpha|}g_{\alpha,b}(z),
	$$
	where
	$
	g_{\alpha,b}\in C^\infty(\overline{\mathbb D}).
	$
	Consequently,
\begin{align}\label{abc}
	b(\zeta)-b(z)
	=
	a_b(z,\zeta)
	+
	\left(
	\sum_{|\alpha|\leq p}
	\frac{(\zeta-z)^{\tilde{\alpha}}}{\tilde{\alpha}!}
	\partial^\alpha(1-|z|^2)^p
	\right)h_p(z)
	\notag\
	&+
	\sum_{|\alpha|\leq p}
	(z-\zeta)^{\tilde{\alpha}}
	(1-|z|^2)^{p+1-|\alpha|}
	g_{\alpha,b}(z) \\
&	+
	\sum_{|\alpha|=p+2}
	(z-\zeta)^{\alpha}
	G_{\alpha,b}(z,\zeta).
\end{align}
		Applying this formula to the function $ u_p$, taking into account that
	$
	\overline\partial  u_p (z)=(1-|z|^2)^p,
	$
	we obtain
	\begin{align}
		 u_p(\zeta)- u_p(z)
		=
		a_{ u_p}(z,\zeta)
		+
		\sum_{|\alpha|\leq p}
		\frac{(\zeta-z)^{\tilde{\alpha}}}{\tilde\alpha!}
		\partial^\alpha(1-|z|^2)^p
		+\notag\\\
		+\sum_{|\alpha|\leq p}
		(z-\zeta)^{\tilde{\alpha}}
		(1-|z|^2)^{p+1-|\alpha|}
		g_{\alpha, u_p}(z)
		+
	\sum_{|\alpha|=p+2}
		(z-\zeta)^{\alpha}
		G_{\alpha, u_p}(z,\zeta).
	\end{align}
	Substituting $\sum_{|\alpha|\leq p}
	\frac{(\zeta-z)^{\tilde{\alpha}}}{\tilde\alpha!}
	\partial^\alpha(1-|z|^2)^p$
	 in \eqref{abc}, we obtain \eqref{eq:symbol-decomposition} with
	$$ a(z,\zeta)= a_{ u_p}(z,\zeta)h_p(z)-a_{b}(z,\zeta),\quad g_\alpha(z) = g_{\alpha, u_p}(z)h_p(z)-g_{\alpha,b}(z), $$
	and $$G_{\alpha}(z,\zeta)= G_{\alpha, u_p}(z,\zeta)h_p(z)-G_{\alpha,b}(z,\zeta).
	$$
\end{proof}

Formula \eqref{eq:symbol-decomposition} yields, at the operator level, the decomposition
\begin{equation*}
	H_b
	= M_{h_p}H_{ u_p}
	+
	\sum_{|\alpha|\leq p}
	M_{(1-|\cdot|^2)^{p+1-|\alpha|}g_\alpha}
	T_{\tilde{\alpha}}
	+
	R_p,
\end{equation*}
where the remainder operator $R_p$ is a finite sum of operators of the form
$$
(R_{\alpha,G_\alpha}f)(z)
= \int_{\mathbb D}
(z-\zeta)^{\alpha}
G_\alpha(z,\zeta)
f(\zeta)
K_\gamma(z,\zeta)
dA_\gamma(\zeta),
\qquad |\alpha|=p+2,
$$
and, for $\beta=(\beta_1,\beta_2)\in\mathbb N^2$ and $\gamma>-1$, $T_\beta$ is the operator defined by
\[
T_\beta f(z)
=
\int_{\mathbb D}
(z-\zeta)^\beta
\frac{f(\zeta)}
{(1-z\overline{\zeta})^{\gamma+2}}
\,dA_\gamma(\zeta),
\]
and $M_g$ denotes  the multiplication operator by $g$ in the spaces considered.\\
Note also that the holomorphic term makes no contribution, since $a(z,.)f$
 is holomorphic and $a(z,z)=0$; hence its Bergman integral vanishes.

\begin{center}
	\section{The operator $T_\beta$}
\end{center}

\subsection{Explicit expressions involving  $T_{\beta}$}
As usual, $\Gamma $ denotes the gamma function defined by
$$
\Gamma (s)= \displaystyle \int _0^\infty t^{s-1}e^{-t}dt,
$$
and $B$ denotes the beta function given by
$$
B(a,b) = \frac{\Gamma(a)\Gamma(b)}{\Gamma (a+b)}.
$$
\begin{theo}\label{theo1}
		Let $\beta=(\beta_1,\beta_2)\in\mathbb N^2$ and let $n \geq \beta_2$. 
		We have 
		$$
		T_\beta (z^n) = Q_n(|z|^2;\beta)z^{n+\beta_1-\beta_2},
		$$
		where
		\begin{equation}
			Q_n(r;\beta)= \displaystyle \sum _{\alpha \leq \beta}
			(-1)^{|\alpha|}\binom{\beta}{\alpha}
			\frac{B(n+\alpha_1+1,\gamma+1)}{B(n+\alpha_1-\alpha_2+1,\gamma+1)}
			r^{\beta_2 -\alpha_2}.
			\end{equation}
				\end{theo}
\begin{proof}
		 Let $\mu_n= \|z^n\|^2_\gamma$. Since
		$$
		(z-\zeta)^\beta = \displaystyle \sum _{\alpha \leq \beta}(-1)^{|\alpha|}\binom{\beta}{\alpha}z^{\beta-\alpha}\zeta^\alpha,
		$$
		and the reproducing kernel is 
		\[
		K(z,\zeta)
		=
		\sum_{k=0}^{\infty}
		\frac{z^k\overline{\zeta}^k}{\mu_k},
		\] 
		we obtain
		\begin{align*}
			T_{\beta} z^n
			&=
			\int_{\mathbb D}
			(z-\zeta)^\beta
			\zeta^n
			K(z,\zeta)
			\,dA_\gamma(\zeta)\\
			&=\displaystyle \sum _{\alpha \leq \beta}
			(-1)^{|\alpha|}\binom{\beta}{\alpha}
			\displaystyle \sum _{k\geq 0}
			\frac{1}{\mu_k}
			z^{\beta_1 +k-\alpha_1} \overline{z}^{\beta_2 -\alpha_2}
			\int_{\mathbb D} \zeta^{\alpha_1 +n}\bar{\zeta}^{\alpha_2 +k} 	
			\,dA_\gamma (\zeta).
		\end{align*}
		Therefore
		\begin{align*}
			T_{\beta} z^n
			&=\displaystyle \sum _{\alpha \leq \beta}
			(-1)^{|\alpha|}\binom{\beta}{\alpha}
			\frac{1}{\mu_{\alpha_1 -\alpha_2 +n}}
			z^{\beta_1 -\alpha_2 +n} \overline{z}^{\beta_2 -\alpha_2}
			\|z^{\alpha_1 +n}\|^2\\
			&=\displaystyle \sum _{\alpha \leq \beta}
			(-1)^{|\alpha|}\binom{\beta}{\alpha}
			\frac{1}{\mu_{\alpha_1 -\alpha_2 +n}}
			|z|^{2(\beta_2 -\alpha_2 )}
			\|z^{\alpha_1 +n}\|^2 z^{n+\beta_1-\beta_2 }\\
			&=\displaystyle \sum _{\alpha \leq \beta}
			(-1)^{|\alpha|}\binom{\beta}{\alpha}
			\frac{\mu_{n+\alpha_1}}{\mu_{n+\alpha_1 -\alpha_2}}
			|z|^{2(\beta_2 -\alpha_2 )}
			z^{n+\beta_1-\beta_2 }.
		\end{align*}	
		It follows that
		$$
		T_{\beta} (z^n) = Q_n(|z|^2;\beta)z^{n+\beta_1-\beta_2},
		$$
		with
		\begin{equation}\label{F1}
			Q_n(r;\beta)= \displaystyle \sum _{\alpha \leq \beta}
			(-1)^{|\alpha|}\binom{\beta}{\alpha}
			\frac{\mu_{n+\alpha_1}}{\mu_{n+\alpha_1 -\alpha_2}}
			r^{\beta_2 -\alpha_2}.
		\end{equation}
Using the formula for the norm in $A^2_\gamma$, we have
	$$
	\mu_n=: \|z^n\|^2_\gamma= \frac{\Gamma(n+1)\Gamma(\gamma+2)}{\Gamma(n+\gamma+2)}.
	$$
Then
	$$
	\frac{\mu_n}{\mu_{n-j}}= \frac{\Gamma(n+1)\Gamma(n-j+\gamma+2)}{\Gamma(n+\gamma+2)\Gamma(n-j+1)}=\frac{B(n+1,\gamma+1)}{B(n-j+1,\gamma+1)}.
	$$
\end{proof}
In the sequel, 
for a sequence $c=( c_j)_{j\geq 0}$, 
 the difference operator $\Delta$ is given by $\Delta c= (c_{j+1}-c_j)_{j\geq 0}$. 
We denote $\Delta _kc=c_{k+1}-c_k$. 
For $m\geq 0$, we write $\Delta ^0c=c$ and $\Delta ^{m+1}c = \Delta (\Delta ^{m}c)$. We have the following useful identity:
$$
\Delta ^m_kc\left( =\left( \Delta ^m\right)_k c\right)  = \displaystyle \sum _{j\leq m}(-1)^{m-j}\binom{m}{j}c_{k+j}.
$$
We also use the Pochhammer symbol  $(a)_m=a(a+1)\dots (a+m-1)$, with the convention $(a)_0=1$.\\
\begin{theo}\label{theo1,5}
		Let $n \geq \beta_2$. 
		We have 
	\begin{equation}\label{Q_nF}
			Q_n(r;\beta)
			=\displaystyle \sum _{k\leq \beta_2}(-1)^k\binom{\beta_2}{k}\frac{(\gamma+2-\beta_2+k)_{\beta_2-k}(\beta_2-k)_{\beta_1}}{(n+\gamma+2-\beta_2+k)_{|\beta|-k}} (1-r)^k.\\		
\end{equation}
	\end{theo}
\begin{proof}
First, we consider the case $\beta_1=0$. By equation (\ref{F1}), we have
		\begin{equation}\label{Q_n(1)}
		Q_n(1;(0,\beta_2-k))= \displaystyle \sum _{j \leq \beta_2-k}(-1)^{j}\ \binom{\beta_2-k}{j}
		\frac{\mu_{n}}{\mu_{n -j}}=(-1)^{\beta_2-k} \Delta ^{\beta_2-k}_0 \left (\frac{\mu_{n}}{\mu_{n -j}}\right) _j.
		\end{equation}
	Since 
	$$
	\Delta _j\left ( \frac{\Gamma(n-j+\gamma+2)}{\Gamma(n-j+1)}\right )_j= -(\gamma+1) \frac{\Gamma(n-j+\gamma+1)}{\Gamma(n-j+1)},
	$$
we get
	$$
	\Delta _j^m\left ( \frac{\Gamma(n-j+\gamma+2)}{\Gamma(n-j+1)}\right )_j= (-1)^m(\gamma+2-m)_m \frac{\Gamma(n-j+\gamma+2-m)}{\Gamma(n-j+1)},
	$$
In particular, we obtain, for large $n$,
	$$
	\Delta _0^m\left ( \frac{\mu_n}{\mu_{n-j}}\right  )_j= \displaystyle (-1)^m(\gamma+2-m)_m\frac{\Gamma (n+\gamma+2-m)}{\Gamma (n+\gamma+2)},
	$$	
	and then 
\[
\begin{array}{lll}
	Q_n(1;(0,\beta_2-k))&= & \displaystyle (\gamma+2-\beta_2+k)_{\beta_2-k}\frac{\Gamma (n+\gamma+2-\beta_2+k)}{\Gamma (n+\gamma+2)}\\
	\\
&=& \displaystyle \frac{(\gamma+2-\beta_2+k)_{\beta_2-k}}{(n+\gamma+2-\beta_2+k)_{\beta_2-k}}.\\
\\
\end{array}
\]
On the other hand, by the definitions of $T_\beta$ and $Q_n$, we have 
		$$
		T_{(0,\beta_2)} (z^n) = Q_n(|z|^2;(0,\beta_2))z^{n-\beta_2}.
		$$
Applying $\bar{\partial}$ to both sides of this equality, we get
		$$\overline{\partial }(T_{(0,\beta_2)}z^n)= \beta_2 T_{(0,\beta_2-1)}z^n= \beta_2Q_n(|z|^2;(0,\beta_2-1))z^{n-(\beta_2-1)},$$
and $$\overline{\partial }\left (Q_n(|z|^2;(0,\beta_2))z^{n-\beta_2}\right )= Q'_n(|z|^2,(0,\beta_2))z^{n-(\beta_2-1)}.$$
Comparing the two expressions, we obtain
$$
Q_n'(r;(0,\beta_2))=\beta_2Q_n(r;(0,\beta_2-1)),
$$ 
and
\[
Q_n^{(k)}(r;(0,\beta_2))=\frac{\beta_2!}{(\beta_2-k)!}Q_n(r;(0,\beta_2-k)),\quad k\leq \beta_2.
\]
By Taylor's formula, we get
	\begin{align}
		Q_n(r;(0,\beta_2)) = &\displaystyle \sum _{k\leq \beta_2}\frac{1}{k!}Q^{(k)}_n(1;(0,\beta_2))(r-1)^k \notag\\ 
		= & \displaystyle \sum _{k\leq \beta_2}\binom{\beta_2}{k}Q_n(1;(0,\beta_2-k))(r-1)^k \notag\\
		=&\displaystyle \sum _{k\leq \beta_2}(-1)^k\binom{\beta_2}{k}\frac{(\gamma+2-\beta_2+k)_{\beta_2-k}}{(n+\gamma+2-\beta_2+k)_{\beta_2-k}} (1-r)^k.\label{TF}
		\end{align}
		This gives the result when $\beta_1=0$.\\
		
\noindent For the general case $\beta_1\geq 1$, we express $Q_n(r;(\beta_1,\beta_2))$ in terms of  $Q_n(r;(0,\beta_2))$.
		We have 
		$$
		T_{\beta} z^n= zT_{(\beta_1-1,\beta_2)}z^n- T_{(\beta_1-1,\beta_2)}z^{n+1}.
		$$
		This means that
		$$
		Q_n(r;\beta)= - \Delta _n\left ( Q_n(r; (\beta_1-1,\beta_2))\right )_n.
		$$
		Therefore
\begin{equation}\label{Q_nTF}
	Q_n(r;\beta) = ( -1)^{\beta_1} \Delta ^{\beta_1}_n\left ( Q_n(r; (0,\beta_2))\right )_n.
\end{equation}
Using the  identity
	$$
	\Delta_n\left (\frac{\Gamma (n+a)}{\Gamma (n+b)}\right )_n= -(b-a)\frac{\Gamma (n+a)}{\Gamma (n+b+1)},
	$$
	we obtain
	$$
	\Delta_n^{\beta_1}\left (\frac{\Gamma (n+a)}{\Gamma (n+b)}\right )_n= (-1)^{\beta_1}(b-a)_{\beta_1}\, \frac{\Gamma (n+a)}{\Gamma (n+b+\beta_1)}.
	$$
	Thus 
\begin{align*}
	\Delta_n^{\beta_1}\frac{(\gamma+2-\beta_2+k)_{\beta_2-k}}{(n+\gamma+2-\beta_2+k)_{\beta_2-k}} &= (\gamma+2-\beta_2+k)_{\beta_2-k}\Delta _n^{\beta_1} \frac{\Gamma(n+\gamma+2-\beta_2+k)}{\Gamma(n+\gamma+2)}\\
	& = (-1)^{\beta_1}(\gamma+2-\beta_2+k)_{\beta_2-k}(\beta _2-k)_{\beta_1}\frac{\Gamma(n+\gamma+2-\beta_2+k)}{\Gamma(n+\gamma+2+\beta_1)}\\
	&= (-1)^{\beta_1}\frac{(\gamma+2-\beta_2+k)_{\beta_2-k}(\beta _2-k)_{\beta_1}}{(n+\gamma+2-\beta_2+k)_{|\beta|-k}}.\\
	\end{align*}
Then, using formulas (\ref{TF}) and (\ref{Q_nTF}), we conclude that 
\begin{align*}
Q_n(r;\beta)& = ( -1)^{\beta_1} \Delta ^{\beta_1}_n\left ( Q_n(r; (0,\beta_2))\right )_n\\
\\
& =(-1)^{\beta_1}\displaystyle \sum _{k\leq \beta_2}(-1)^k\binom{\beta_2}{k}\Delta _n^{\beta_1}\frac{(\gamma+2-\beta_2+k)_{\beta_2-k}}{(n+\gamma+2-\beta_2+k)_{\beta_2-k}} (1-r)^k.\\
\\
&=\displaystyle \sum _{k\leq \beta_2}(-1)^k\binom{\beta_2}{k}\ \frac{(\gamma+2-\beta_2+k)_{\beta_2-k}(\beta _2-k)_{\beta_1}}{(n+\gamma+2-\beta_2+k)_{|\beta|-k}}(1-r)^k.
\end{align*}	
The proof is complete.
\end{proof}	
\subsection{Estimates for the singular values of the operator $T_\beta$}\label{sec T_beta}
The following result is well known and straightforward. We state it as a lemma for future reference, as it will be used repeatedly in the sequel.
\begin{lem}\label{basic}
		Let $H_1$and $H_2$ be two Hilbert spaces, and let $T: H_1\to H_2$ be a bounded operator. Assume that there exists an orthonormal basis  $(e_n)$ of $H_1$ such that $( Te_n)_{n\geq N}$ is an orthogonal system in $H_2$ for some integer $N$. Let $\lambda >0$. Then
		$$\|Te_n\| = O(n^{-\lambda}),\quad  (\text {resp.}\  \|Te_n\| \sim C\,  n^{-\lambda})$$
		implies that  $T$ is compact and 
		$$s_n(T) = O(n^{-\lambda}),\quad   (\text {resp.}\  s_n(T)  \sim C\,  n^{-\lambda}).$$
	\end{lem}
\begin{theo}\label{TT_beta}
		Let $g$ be a bounded function on $\mathbb{D}$. Let $\beta \in \mathbb{N}^2\setminus \{(0,0)\}$ and $q\geq 0$ such that $|\beta|+q>0$.
		We have
		$$
		s_n\left( M_{(1-|\cdot|^2)^{q}g}
		T_{{\beta}}\right)  =
		O \left( n^{-q-|\beta|}\right),\quad n\to\infty.
		$$
	\end{theo}
	\begin{proof}
		Since $g$ is bounded, we have 
		$s_n\left( M_{(1-|\cdot|^2)^{q}g}T_{{\beta}}\right) 
		\leq \| g \|_{\infty}s_n\left( M_{(1-|\cdot|^2)^{q}}T_{{\beta}}\right) $. 
		By Theorem \ref{theo1}, the sequence $\left (\displaystyle M_{(1-|\cdot|^2)^{q}}T_{{\beta}}\frac{z^n}{\|z^n\|_\gamma} \right )_{n\geq \beta_2}$ is an orthogonal system in $L^2_\gamma$. Moreover, by Theorem \ref{theo1,5}, for $n\geq \beta_2$, we have
		\begin{align*}
			\|  M_{(1-|\cdot|^2)^{q}}T_\beta  (z^n) \|_\gamma
			&= \|(1-|z|^2)^{q}Q_n(|z|^2;\beta)z^{n+\beta_1-\beta_2}\|_\gamma\\
			\\
			&=\left \|\displaystyle \sum _{k\leq \beta_2}(-1)^k\binom{\beta_2}{k}\frac{(\gamma+2-\beta_2+k)_{\beta_2-k}(\beta_2-k)_{\beta_1}}{(n+\gamma+2-\beta_2+k)_{|\beta|-k}} (1-|z|^2)^{q+k}z^{n+\beta_1-\beta_2}\right \|_\gamma\\
			\\
			&\leq \displaystyle \sum _{k\leq \beta_2}\binom{\beta_2}{k} \left |\frac{(\gamma+2-\beta_2+k)_{\beta_2-k}(\beta_2-k)_{\beta_1}}{(n+\gamma+2-\beta_2+k)_{|\beta|-k}}\right |\| (1-|z|^2)^{q+k}z^{n+\beta_1-\beta_2}\|_\gamma
		\end{align*}
		Using the facts that
		$$
		(n+\gamma+2-\beta_2+k)_{|\beta |-k} \asymp n^{|\beta |-k}\ \text{and} \ \| (1-|z|^2)^{q+k}z^{n+\beta_1-\beta_2}\|_\gamma \asymp n^{-q-k-(\gamma+1)/2},
		$$
		we obtain
		$$
		\|M_{(1-|\cdot|^2)^{q}}T_{\beta}z^n\|_\gamma
		\lesssim n^{-|\beta|-q-(\gamma+1)/2}.
		$$
		Since $\|z^n\|\asymp n^{-\frac{\gamma+1}{2}}$ we deduce
		$$
		\|  M_{(1-|\cdot|^2)^{q}}T_\beta  \left (\frac{z^n}{\|z^n\|_\gamma}\right ) \| = O(n^{-|\beta |-q} )
		$$
		The result then follows from Lemma \ref{basic}.
	\end{proof}

\begin{center}
	\section{The principal part}
\end{center}
Our objective is now to establish a relationship between the singular values of $M_{h_p}H_{ u_p}$ and those of $H_{ u_p}$. 
The idea of the proof of the main result in this section (Theorem \ref{thm:principal-asymptotic}) is based on  Pushnitski's technique \cite {Pus} (see also \cite{BEMN}).
\\
\subsection{Asymptotic spectral decomposition}
Here, we will see that
\[
s_n(M_{h_p}H_{ u_p})
\sim
 \|h_p\|_{L^{1/(p+1)}(\mathbb T)}s_n(H_{ u_p}),
\quad n\to\infty.
\]
More generally, 
Let $\omega: \mathbb{D} \to ]0, +\infty[$ be an integrable radial weight on $\mathbb{D}$. 
Let $L^2_\omega$ be the Hilbert space of all measurable functions $f$ on $\mathbb{D}$ such that
$$
\| f \| _{L^2_\omega} := \left ( \displaystyle \int _\mathbb{D} |f(z)|^2dA_\omega(z) \right )^{1/2} <\infty,
$$
Where $dA_\omega=\omega dA$. 
The weighted Bergman space $A^2_{\omega}$ associated with $\omega$ is the subspace of $L^2_\omega$ of holomorphic functions on $\mathbb{D}$ given by
$$
A^2_{\omega}= \big\{ f \in \text{Hol} (\mathbb{D}):\ \ \| f \| _\omega := \left ( \displaystyle \int _\mathbb{D} |f(z)|^2 dA_\omega(z) \right )^{1/2} <\infty\big\}.
$$  
Assume that $A^2_\omega$ is a reproducing kernel Hilbert space.  
The reproducing Kernel of $A^2_\omega $ will be denoted by $K^\omega $ (or simply  $K$).
Let $g$ be a function in $\mathcal{C} \left( \overline{\mathbb{D}}\right) $. 
Let $T_v:A^2_\omega\to L^2_\omega$ be the operator defined by
$$
(T_vf)(z)=\int_{ \mathbb{D} }f(\zeta)v(z,\zeta)K(z,\zeta)\omega(\zeta)dA(\zeta),\,\, f\in A^2_\omega, z\in\mathbb{D}.
$$
Let $J:A^2_\omega \to L^2_\omega$ be the canonical inclusion. We have $JJ^*= P_\omega$. Let $\tilde{T}_v$ be the extension of $T_v$ given by
$$
(\tilde{T}_vf)(z)=\int_{ \mathbb{D} }f(\zeta)v(z,\zeta)K(z,\zeta)\omega(\zeta)dA(\zeta),\,\, f\in L^2_\omega, z\in\mathbb{D}.
$$
We have $T_v= \tilde{T}_vJ$.\\

\noindent Let $r\in (0,1)$ and let  ${\cal{A}_r}$ be the class of bounded operators $A$ on $L^2_\omega$ such that
	$$
	 M_{\chi_{E}} A M_{\chi_{F}} \in  \mathcal{S}_r.
	$$	
	for any two nonempty Borel subsets $E$ and $F$ on $\mathbb{D}$ satisfying $d(E,F)>0$.\\
We also set 
$${\cal{A}_0} =\displaystyle \cap _{r\in (0,1)}{\cal{A}}_r.$$
	
The following lemma plays an important role in the proof of the main result of this section.
\begin{prop}\label{Bprop}
	Let $\omega$ be a radial weight and let $r \in (0,1)$. Then, the class ${\cal{A}_r}$ is a sub-algebra of $ {\cal{L}}(L^2_\omega)$ stable under the adjoint operation. Moreover, if $P_\omega  \in {\cal{A}_r}$, then for any 
	$v\in \mathcal{C}^\infty \left( \overline{\mathbb{D}}\times\overline{\mathbb{D}}\right)$, we have
	$$
	\tilde{T}_v \in {\cal{A}_r}.
	$$
\end{prop}
\begin{proof}
It is clear that $ {\cal{A}_r}$ is a vector subspace of $ {\cal{L}}(L^2_\omega)$ and contains the identity and is stable under taking adjoints. It remains to prove the stability under composition.\\
Let $A,B \in {\cal{A}_r}$ and let $E$ and $F$ be two Borel subsets  of $\mathbb{D}$ such that $d(E,F):=d>0$. 
Let 
$$U= \{ z\in \mathbb{D}:\, d(z,E)<d/3\}.$$
We have
\[
\begin{array}{lll}
 M_{\chi_{E}} AB M_{\chi_{F}}& = & M_{\chi_{E}} A(M_{\chi_{U}}+M_{\chi_{\mathbb{D}\setminus U}}) BM_{\chi_{F}} \\
 \\
 & = & M_{\chi_{E}} AM_{\chi_{U}}BM_{\chi_{F}}+  M_{\chi_{E}} AM_{\chi_{\mathbb{D}\setminus U}} BM_{\chi_{F}} \\ 
\end{array}
\]
Both $M_{\chi_{U}}BM_{\chi_{F}}$, $M_{\chi_{E}} AM_{\chi_{\mathbb{D}\setminus U}} $ belong to $S_r$. The ideal property of $S_r$ then, yields that $M_{\chi_{E}} AB M_{\chi_{F}}\in S_r$. Hence $AB \in   {\cal{A}_r}$.\\

Assume now that $P_\omega  \in {\cal{A}_r}$. Since $v\in \mathcal{C}^\infty \left( \overline{\mathbb{D}}\times\overline{\mathbb{D}}\right)$, $v$ can be written
		\[
		v(z,\zeta) = \sum_{(n, m) \in \mathbb{Z}^2} c_{n,m} \, \alpha_n (z)\beta_m (\zeta),
		\]
		with $|\alpha_n (z)|=|\beta_m (\zeta)|=1$ and 
		$$
		|c_{n,m}|\leq C_N (1+|n|)^{-N} (1+|m|)^{-N},
		$$
		for all $N>0$. In particular $\displaystyle  \sum_{(n, m) \in \mathbb{Z}^2} |c_{n,m}|^r  <\infty.$.
		Then 
		$$
		\tilde{T}_{v}= \sum_{(n, m) \in \mathbb{Z}^2} c_{n,m} M_{{\alpha_n}} P_\omega M_{{\beta_m}},
		$$
		and
		$$
		 M_{\chi_{E}} \tilde{T}_{v} M_{\chi_{F}} = \sum_{(n, m) \in \mathbb{Z}^2} c_{n,m} M_{{\alpha_n}} M_{\chi_{E}}  P_\omega  M_{\chi_{F}}  M_{{\beta_m}}.
		$$
	We get
\[
\begin{array}{lll}
		 \|M_{\chi_{E}} \tilde{T}_{v} M_{\chi_{F}}\|^r_{S_r} & \leq &\displaystyle \sum_{(n, m) \in \mathbb{Z}^2} |c_{n,m}|^r  \|M_{{\alpha_n}} M_{\chi_{E}}  P_\omega  M_{\chi_{F}}  M_{{\beta_m}}\|^r_{S_r}\\
		 \\
		& \leq &\| M_{\chi_{E}}  P_\omega  M_{\chi_{F}}  \|^r_{S_r}\displaystyle  \sum_{(n, m) \in \mathbb{Z}^2} |c_{n,m}|^r  <\infty.
	\end{array}
	\]	
	Then $M_{\chi_{E}} \tilde{T}_{v} M_{\chi_{F}}\in S_r$ and $\tilde{T}_v \in {\cal{A}_r}$.
\end{proof}
\begin{cor}\label{Bcor}
Let $\omega$ be a radial weight and assume that $P_\omega  \in {\cal{A}_0}$. Let $v\in \mathcal{C}^\infty \left( \overline{\mathbb{D}}\times\overline{\mathbb{D}}\right)$, then for any two nonempty Borel subsets $E$ and $F$ on $\mathbb{D}$ satisfying $d(E,F)>0$, we have
	$$
	\left (M_{\chi_{E}}T_v\right ) \, \left ( M_{\chi_{F}}T_v\right )^* \in \displaystyle \cap _{r>0}S_r.
	$$
\end{cor}
\begin{proof}
Since $T_v= \tilde{T}_vJ$ and $JJ^*=P_\omega$, we have
$$
\left (M_{\chi_{E}}T_v\right ) \, \left ( M_{\chi_{F}}T_v\right )^*= M_{\chi_{E}}\tilde{T}_v P_\omega \tilde{T}^*_v M_{\chi_{F}}.
$$
By hypothesis $P_\omega\in {\cal{A}_0}$ and by Proposition \ref{Bprop}, we have $\tilde{T}_v,\, \tilde{T}_v^* \in  {\cal{A}_0}$. By Proposition \ref{Bprop} again we obtain $\tilde{T}_v P_\omega \tilde{T}^*_v \in  {\cal{A}_0}$. That is $M_{\chi_{E}}\tilde{T}_v P_\omega \tilde{T}^*_v M_{\chi_{F}}  \in \displaystyle \cap _{r>0}S_r$. Hence $\left (M_{\chi_{E}}T_v\right ) \, \left ( M_{\chi_{F}}T_v\right )^*\in \displaystyle \cap _{r>0}S_r$. The proof is complete.
\end{proof}
 We assume in the sequel that $v$ belongs to $\mathcal{C}^\infty \left( \overline{\mathbb{D}}\times \overline{\mathbb{D}}\right)$ verifying a rotational covariance condition
 $$
 v(\eta z,\zeta)=\overline{\eta}^m v(z,\overline{\eta}\zeta),
 $$
  for some $m\in\mathbb{N}$ and
 for all $\eta\in\mathbb{T}$.
 Assume that there exist positive constants $c$ and $r$ such that  $s_n(T_v)\sim c\, n^{-1/r}$. 
 We will prove that, if $
 M_{\chi_{E}}P_\omega M_{\chi_{F}} \in \displaystyle \cap _{r>0} \mathcal{S}_r,
 $	
 for any nonempty sets $E$ and $F$ on $\mathbb{D}$ such that $d(E,F)>0$, then
 	$$
 n^{1/r}s_n\left( M_g T_v\right)\to c \|g\|_{L^{r} (\mathbb{T})},\,\, n\to \infty. 
 $$
 \\ 
In the sequel, for a compact operator $ T$
 between two Hilbert spaces, let $n(s,T)$ be the singular-value counting function given by
$$
n(s,T)=\# \{ n: \ s_n(T) \geq s\} ,\quad s>0,
$$
and let
$$
D _r (T):=\displaystyle\limsup_{s\to 0^+}s^{r} n(s,T)\quad\mbox{and}\quad d _r (T):=\displaystyle\liminf_{s\to 0^+}s^{r} n(s,T).
$$
Let us denote
$$
\Sigma_r:=\left\lbrace T\in S_\infty:\quad s^{r} n(s,T)=O(1) \right\rbrace 
$$
and
$$
\quad \Sigma^0_r:=\left\lbrace T\in S_\infty:\quad s^{r} n(s,T)=o(1) \right\rbrace.
$$ 
Here, $S_\infty$ is the set of compact operators between the Hilbert spaces considered.
\begin{theo}\label{key}
	Let $g\in \mathcal{C} \left( \overline{\mathbb{D}}\right) $.
	Let $\omega$ be a radial weight such that 
	$
	M_{\chi_{E}}P_\omega M_{\chi_{F}} \in \displaystyle \cap _{r>0} \mathcal{S}_r,
	$	
	for any nonempty Borel subsets $E$ and $F$ on $\mathbb{D}$ such that $d(E,F)>0$.	
	Let
	$v\in \mathcal{C}^\infty \left( \overline{\mathbb{D}}\times\overline{\mathbb{D}}\right)$ such that, for some $m\in\mathbb{N}$, we have
	$
	v(\eta z,\zeta)=\overline{\eta}^mv(z,\overline{\eta}\zeta),
	$
	for all $\eta\in\mathbb{T}$.\\
	If $s_n(T_v)\sim c n^{-1/r},$ for some positive constants $c$ and $r$,
	then
	$$
	n^{1/r}s_n\left( M_g T_v\right)\to c \|g\|_{L^{r} (\mathbb{T})} ,\,\, n\to \infty. 
	$$
\end{theo}
For the  proof we need the following lemma due to A. Pushnitski \cite {Pus}. 
For an arc $\delta=\{e^{i\theta}:\quad \theta_1\leq \theta<\theta_2\}\subset \mathbb{T}$ , $R_N^\delta$ will denote
$$
R_N^\delta=\{z=re^{i\theta}:\quad 0<1-r \le 2\pi/N,\;    \theta_1\leq \theta<\theta_2\},\quad N=1,2,...
$$

\begin{lem}\label{lem1} Let $\omega $ be a radial weight
such that 
$
M_{\chi_{E}}P_\omega M_{\chi_{F}} \in \displaystyle \cap _{r>0} \mathcal{S}_r,
$ 	
for any nonempty sets $E$ and $F$ on $\mathbb{D}$ such that $d(E,F)>0$. 
Assume that $D_{r}(T_v)$ is finite. For $N\ge 1$,
we have the following assertions.
	\begin{enumerate}
		\item Let $g$ be a bounded function on $\mathbb{D}$. We have
		$$
		D_{r}( M_g T_v)\leq \|g\|_{\infty}^r D_{r}(T_v).
		$$
		\item Let $\delta_1, \delta _2$ be two arcs of $\mathbb{T}$ such that $\overline{\delta_1}\cap\overline{ \delta _2} = \emptyset$. Then 
		$$
		\left(  M_{\chi_{R_N^{\delta _1}}}T_v\right)\left( M_{\chi_{R_N^{\delta _2}}}T_v\right)^\ast\in \displaystyle \cap _{r>0} \mathcal{S}_r.
		$$		
		\item Let $\delta\subset\partial\mathbb{D}$ be an arc such that $|\delta|<2\pi$. Then
		$$
		D_{r}\left(  {\chi_{R_N^\delta}}T_v\right) \leq |\delta| D_{r}(T_v).
		$$ 
		\item Let $\delta_1, \delta _2$ be two arcs of $\mathbb{T}$ such that $\overline{\delta_1}\cap\overline{ \delta _2}$ consists of a single point. Then 
		$$
		\left(  M_{\chi_{R_N^{\delta _1}}}T_v\right)\left(  M_{\chi_{R_N^{\delta _2}}}T_v\right)^\ast\in \displaystyle \Sigma_{r/2}^0 .
		$$		
	\end{enumerate}
\end{lem}

\begin{proof}
		The proof is analogous to the one given for Lemma $7.2$ in \cite{BEMN}. The second assertion comes from Corollary \ref{Bcor}. Only the third point remains to be clarified.\\
		Let $N\in\mathbb{N}^\ast$ such that $\frac{2\pi}{N+1}\le |\delta|<\frac{2\pi}{N}$ and let 
		$$
		\delta_n:=e^{2\pi in/N}\delta,\quad n=1,2...,N.
		$$ 
		Let $R_N^n:=R_N^{\delta_n}$. For $k,j\in\{1,2,...,N\}$, let $\eta=e^{i2\pi\frac{|k-j|}{N}}$. 
		Let $V_\eta:A^2_\omega\to A^2_\omega$ and $\tilde{V}_\eta:L^2_\omega\to L^2_\omega$ be the operators defined by
		$$
		\left( 	V_\eta f\right) z=\overline{\eta}^m f(\eta z) \mbox{ and } \left( 	\tilde{V}_\eta f\right) z=f(\eta z)
		$$
		Notice that $	V_\eta$ and $	\tilde{V}_\eta$ are unitary operators. Since $\omega$ is radial then the reproducing kernel $K$ of $A^2_\omega$ satisfies
		$
		K(\eta z,\zeta)=K(z,\overline{\eta}\zeta),
		$
		for all $\eta\in\mathbb{T}$. Indeed,  since $\omega$ is radial then $\left( e_n(z)=\frac{z^n}{\|z^n\|_\omega}\right)_n$ is an orthonormal basis of $A^2_\omega$, then
		$$
		K(\eta z,\zeta)=\displaystyle\sum_{n=0}^{\infty}\overline{e_n(\zeta)}e_n(\eta z)
		=\displaystyle\sum_{n=0}^{\infty}\overline{e_n(\overline{\eta}\zeta)}e_n( z)
		=	K( z,\overline{\eta}\zeta),\,\,\eta\in\mathbb{T}.	$$	
		We have	
		\begin{align*}
			(M_{\chi_{R^j_N}} T_v)(V_\eta f)(z)
			&= \overline{\eta}^m \chi_{R^j_N}(z) \int_{\mathbb{D}} f(\eta \zeta) v(z, \zeta) K(z,\zeta)\omega(\zeta) \, dA(\zeta) 	\\
			&= \overline{\eta}^m \chi_{R^j_N}(z) \int_{\mathbb{D}} f(\zeta) v(z, \overline{\eta}\zeta) K(z,\overline{\eta}\zeta)\omega(\overline{\eta}\zeta) \, dA(\zeta) 	\\
			&= \chi_{R^j_N}(z) \int_{\mathbb{D}} f(\zeta) v(\eta z, \zeta) K(\eta z,\zeta)\omega(\zeta) \, dA(\zeta) 	 \\
			&= \chi_{R^j_N}(z) (T_v f)(\eta z)
		\end{align*}
		Therefore,
		\begin{align*}
			\left( \tilde{V}^{-1}_\eta  M_{\chi_{R^j_N}} T_v V_\eta\right) (f)(z) 
			&= \chi_{R^j_N}(\overline{\eta} z) (T_vf)(|\eta|^2 z)\\
			&= \chi_{R^{k}_N}(z) (T_v f)(z).
		\end{align*}
		It follows that
		$$
		\tilde{V}^{-1}_\eta 	M_{\chi_{R^j_N}} T_v V_\eta
		=	M_{\chi_{R^k_N}} T_v
		$$
		Now, for all $s>0$, we have
		$$
		n(s, M_{\chi_{R^k_N}} T_v)
		=n(s,  \tilde{V}^{-1}_\eta 	M_{\chi_{R^j_N}} T_v V_\eta)
		\le n(s,  \|\tilde{V}^{-1}_\eta\|\, \|V_\eta\|
		M_{\chi_{R^j_N}} T_v)
		= n(s,  M_{\chi_{R^j_N}} T_v).
		$$
		similarly, we obtain the inverse inequality. Hence
		$$
		n(s, M_{\chi_{R^k_N}} T_v)=	n(s, M_{\chi_{R^j_N}} T_v),\,\, k,j\in\{1,2,...,N\}.
		$$
		From this point on, the rest of the proof is similar to that of the Lemma $7.2$ in \cite{BEMN}.
	\end{proof}

We shall also make use of the following perturbation result for singular values, commonly known as the Ky Fan lemma (see \cite{BS}).

\begin{lem}
	\label{ky-fan}
	Let $A$ and $B$ be compact operators between two Hilbert spaces and let $c,\, r>0$.
	Assume that 
	$$
	s_n(A)\sim c\, n^{-r} \mbox{ and }
	s_n(B)=o(n^{-r}),
	\quad n\to\infty.
	$$
	Then
	$$
	s_n(A+B)\sim s_n(A),
	\quad n\to\infty.
	$$
\end{lem}

\begin{proof}[Proof of Theorem \ref{key}.]
		Let $\delta\subset\mathbb{T}$ be an arc such that $|\delta|=\frac{2\pi}{N}$, where $N\in \mathbb{N} ^\ast$.
		Let
		$$
		R_N=\{z=re^{i\theta}\in\overline{\mathbb{D}}:\quad r>1-1/N \},
		$$
		$$
		R_N^k=\{z=re^{i\theta}\in R_N:\quad \frac{2\pi k}{N}\le\theta<  \frac{2\pi (k+1)}{N}\},\quad k=0,1...,N-1.
		$$
		And let
		$$
		h:=\displaystyle\sum_{k=0}^{N-1}\chi_{R_N^{k}} = 1- \chi_{\mathbb{D} \setminus R_N} .
		$$
		Notice that $M_{\chi_{\mathbb{D} \setminus R_N}}T_v$ belongs to $\Sigma^0_r$. Hence, by Ky Fan lemma, we have
		$$
		D_{r}(T_v)=D_{r}(M_h T_v + M_{\chi_{\mathbb{D} \setminus R_N}}T_v)
		= D_{r}(M_h T_v).
		$$
		Therefore, by \cite[Theorem 2.2]{Pus} and Lemma \ref{lem1}, we have
		\begin{align*}
			D_{r}(T_v)
			&=  D_{r}\left( \displaystyle\sum_{k=0}^{N-1} M_{\chi_{R_N^k}} T_v\right)\\
			&=   \displaystyle\sum_{k=0}^{N-1}D_{r} ( M_{\chi_{R_N^k}}T_v)\\
			& =  N D_{r} ( M_{\chi_{R_N^\delta}}T_v). 
		\end{align*}
		It follows that $D_{r}( M_{\chi_{R_N^\delta}}T_v)=\frac1N D_{r}(T_v)$. 
		Similarly, we obtain $d_{r}( M_{\chi_{R_N^\delta}}T_v)=\frac1N d_{r}(T_v)$.\\
		From this, for a continuous function $g$ on $\overline{\mathbb{D}}$, 
		we obtain (similarly to the proof of the second assertion of \cite[Proposition 7.3]{BEMN} )
		$$
		\| g \| _{L^r (\mathbb{T})}^r d_r (T_v) \leq d_r ( M_{g}T_v)\leq D_r (M_{g} T_v)\leq \| g \|_{L^r (\mathbb{T})}^r D_r (T_v).
		$$
		Since $D_r (T_v) = d_r (T_v)=c^r$, then 
		$$
		D_r (M_{g} T_v)=d_r ( M_{g}T_v)=\| g \| _{L^r (\mathbb{T})}^r c^r.
		$$
		Therefore, we have
		$$
		n^{1/r}s_n(M_g T_v) \to  c\| g \| _{L^r (\mathbb{T})}.
		$$
	\end{proof}


\subsection{Asymptotic behavior of the singular values of the principal part}\label{pp}

The aim of this section is to determine the asymptotic behavior of
the singular values of the principal part of $H_b$,
$
M_{h_p}H_{ u_p},
$ appearing in the decomposition of the Hankel operator $H_b$. \\
Recall that
\[
\overline{\partial}b(z)
=
(1-|z|^2)^p h_p(z)
+
(1-|z|^2)^{p+1}g(z),
\]
where $h_p\ , g \in C^\infty(\overline{\mathbb D})$, and the model symbol $ u_p$ is defined by
$$ 
 u_p(z) = \begin{cases} 
	\frac{1}{p+1}
	\frac{1-(1-|z|^2)^{p+1}}{z} & \text{if } z\neq 0 \\ 
	0 & \text{if } z = 0 
\end{cases}
$$
The following proposition gives the asymptotic behavior of the singular
values of $H_{ u_p}$.

\begin{prop}
	\label{prop:sv-model}
	Let $p\ge 0$. The operator
	$H_{u_p}$ is compact on $A^2_\gamma$ and its singular values
	satisfy
	\begin{equation}
		\label{eq:sv-model-main}
		s_n(H_{u_p})
		\sim
		C_{\gamma,p}\,n^{-(p+1)},
		\qquad n\to\infty,
	\end{equation}
	where $C_{\gamma,p}>0$ is the constant given by
	\[
	C_{\gamma, p}^2
	=
	\frac{1}{( p+1)^2}
	\left[
	\frac{\Gamma(2 p+\gamma+3)}
	{\Gamma(\gamma+1)}
	-
	\frac{\Gamma( p+\gamma+2)^2}
	{\Gamma(\gamma+1)^2}
	\right].
	\]
\end{prop}

\begin{proof}
	We have
	\[
	 u_p(z)z^{n+1}
	=
	\frac{1}{ p+1}
	\left[1-(1-|z|^2)^{ p+1}\right]z^n.
	\]
	Let $P_\gamma: L^2_\gamma \to A^2_\gamma$ be the Bergman projection. Since $(1-|z|^2)^{ p+1}$ is radial,
	\[
	P_\gamma\bigl((1-|z|^2)^{ p+1}z^n\bigr)
	=
	{\cal{A}}_n(\gamma, p+1)z^n,
	\]
	where
	\[
	{\cal{A}}_n(\gamma, p+1)
	=
	\frac{B(n+1, p+\gamma+2)}
	{B(n+1,\gamma+1)}
	=\frac{\Gamma( p+\gamma+2) \Gamma(n+\gamma+2)}
	{\Gamma(\gamma+1) \Gamma(n+ p+\gamma+3)}= \frac{(\gamma+1)_{p+1}}{(n+\gamma+2)_{p+1}}
	\]		
Then,
	\begin{align*}
		\|H_{ u_p}z^{n+1}\|^2_\gamma &=  \frac{1}{( p+1)^2} \left \| (1-|z|^2)^{ p+1}z^n-P_\gamma\bigl((1-|z|^2)^{ p+1}z^n\right \|^2_\gamma\\
		&= \frac{1}{( p+1)^2}\left (  \| (1-|z|^2)^{ p+1}z^n\|^2_\gamma-\|P_\gamma\bigl((1-|z|^2)^{ p+1}z^n \|^2_\gamma \right )\\
			&=\frac{1}{( p+1)^2} \left (  \| (1-|z|^2)^{ p+1}z^n\|^2_\gamma -{\cal{A}}_n(\gamma, p+1)^2\|z^n\|_\gamma^2
		\right),
	\end{align*}
	Using the standard identities,
	$$  \| (1-|z|^2)^{ p+1}z^n\|^2 =(\gamma+1)B(n+1,2p+\gamma+3),\ \text{and}\ \ \|z^n\|^2= \frac{\Gamma(n+1)\Gamma(\gamma+2)}{\Gamma(n+\gamma +2)},$$
	we deduce 
	$$
	\frac{ \| (1-|z|^2)^{ p+1}z^n\|^2}{\|z^n\|^2}=
	\frac{\Gamma(2p+\gamma+3)\Gamma(n+\gamma+2)}{\Gamma(\gamma+1)\Gamma(n+\gamma+2p+4)}= \frac{(\gamma+1)_{2p+2}}{(n+\gamma+2)_{2p+2}}.
	$$
Then we obtain
\begin{align*}
\frac{\|H_{ u_p}z^{n+1}\|^2_\gamma}{\|z^n\|^2_\gamma}
&= \frac{1}{( p+1)^2}\left [ \frac{(\gamma+1)_{2p+2}}{(n+\gamma+2)_{2p+2}}-\left ( \frac{(\gamma+1)_{p+1}}{(n+\gamma+2)_{p+1}}\right )^2\right ].
\end{align*}
	Therefore, since $\frac{\|z^{n+1}\|^2_\gamma}{\|z^n\|^2_\gamma} \to 1$ as $n\to \infty$, we have
	\begin{align*}
		\frac{\|H_{ u_p}z^{n+1}\|_\gamma^2}
		{\|z^{n+1}\|_\gamma^2}
		&\sim
		\frac{1}{( p+1)^2}
		\left[
		\frac{\Gamma(2 p+\gamma+3)}
		{\Gamma(\gamma+1)}
		-
		\frac{\Gamma( p+\gamma+2)^2}
		{\Gamma(\gamma+1)^2}
		\right]
		n^{-2 p-2}.
	\end{align*}
	Set
	\[
	C_{\gamma, p}^2
	=
	\frac{1}{( p+1)^2}
	\left[
	\frac{\Gamma(2 p+\gamma+3)}
	{\Gamma(\gamma+1)}
	-
	\frac{\Gamma( p+\gamma+2)^2}
	{\Gamma(\gamma+1)^2}
	\right].
	\]
	It follows that
	\[
	\frac{\|H_{ u_p}z^{n+1}\|_\gamma}
	{\|z^{n+1}\|_\gamma}
	\sim
	C_{\gamma, p}n^{- p-1},
	\quad n\to\infty.
	\]
Then, by Lemma \ref{basic}, we obtain
	\begin{equation}
		\label{eq:model-asymptotic-final}
		s_n(H_{ u_p})
		\sim C_{\gamma, p}n^{- p-1},
		\quad n\to\infty.
	\end{equation}
	The proof is complete.
\end{proof}

\begin{theo}\label{thm:principal-asymptotic}
Let $C_{\gamma,p}$ be the constant given in Proposition \ref{prop:sv-model}. We have
\[
s_n(M_{h_p}H_{ u_p})
\sim
C_{\gamma,p}\, \|h_p\|_{L^{1/(p+1)}(\mathbb T)}n^{-p-1},
\quad n\to\infty.
\]
\end{theo}
\begin{proof}
	Let $E$ and $F$ be nonempty sets  on $\mathbb{D}$ such that $d(E,F)>0$. We have 
	$
	M_{\chi_{E}}P_\gamma M_{\chi_{F}} \in \displaystyle \cap _{r>0} \mathcal{S}_r
	$. 	
	Indeed, let 
	$$V_E= \{z\in\mathbb{C}: d(z,E)< d/3\},\quad V_F= \{z\in\mathbb{C}: d(z,F)< d/3\},$$
	where $d:=d(E,F)$. 
	By appllying Urysohn's Lemma, let $u, v\in\mathcal C^\infty_c(\mathbb{C})$, $0\le u,v\le 1$ such that $u=1$ on $\overline{E}$, $v=1$ on $\overline{F}$, $supp(u)\subset V_E$ and  $supp(v)\subset V_F$.
	We have
	$$
	M_{\chi_{E}}P_\gamma M_{\chi_{F}}=M_{\chi_{E}}M_u P_\gamma M_v M_{\chi_{F}}.
	$$
	Since 
	$$(M_u P_\gamma M_v f) (z)=\int_{ \mathbb{D} }f(\zeta) L(z,\zeta) dA_\gamma (\zeta), 
	$$
	with $$L(z,\zeta)=\frac{u(z)v(\zeta)}{(1-\overline{\zeta}z)^{\gamma+2}} \in  \mathcal{C}^\infty \left( \overline{\mathbb{D}}\times\overline{\mathbb{D}}\right),$$
	then 
	$M_{u}P_\gamma M_{v} \in \displaystyle \cap _{r>0} \mathcal{S}_r$. Hence $M_{\chi_{E}}P_\gamma M_{\chi_{F}} \in \displaystyle \cap _{r>0} \mathcal{S}_r$. 
	The theorem is then obtained by combining Proposition \ref{prop:sv-model} and Theorem \ref{key}.
\end{proof}


\section{Proof of the main theorem }
\label{sec:proof-main}

We are now ready to prove Theorem \ref{main-theorem}.
 The argument combines the decomposition of the symbol obtained in Section~\ref{sec:decomposition},
the singular-value estimates for the auxiliary operators $T_\beta$
established in Section \ref{sec T_beta}, and Theorem \ref{thm:principal-asymptotic} in Section \ref{pp}. We begin with the following lemma.
\begin{lem}\label{reste}
	Let $\alpha \in \mathbb{N}^2\setminus \{(0,0)\}$ and let $G\in C^\infty(\overline{\mathbb{D}}\times \overline{\mathbb{D}})$. Let 
	$$
	R_{\alpha,G} f(z)= \displaystyle \int _{\mathbb{D}}(z-\zeta)^{ {\alpha} }G(z,\zeta)f(\zeta)K(z,\zeta)dA_\gamma(\zeta),\quad f\in A^2_\gamma.
	$$
	Then $R_{\alpha,G}$ is compact and $s_n(R_{\alpha,G}) = O(1/n^{|\alpha |})$.
\end{lem}
\begin{proof}
	Let $q$ be a large integer. Using the Taylor expansion of $G$, one can write 
	$$
	G(z,\zeta)= \displaystyle \sum _{|\beta| \leq q}(z-\zeta)^\beta g_\beta(z)+ \displaystyle \sum _{|\beta|= q+1}(z-\zeta)^\beta{\tilde{G}}_\beta(z,\zeta),
	$$
	where $g_\beta\in C^\infty\left(  \overline{\mathbb{D}}\right) $ and  $\tilde{G}_\beta \in C^\infty \left( \overline{\mathbb{D}}\times \overline{\mathbb{D}}\right) $.
	Therefore
	$$
	R_{\alpha,G}=\displaystyle \sum _{|\beta| \leq q} M_{g_\beta}T_{{\alpha}+\beta} 
	+\displaystyle \sum _{|\beta|= q+1} 
	R_{\alpha+\beta, \tilde{G}_\beta}.
	$$
	Let  $r$ be an integer and let $|\beta|=q+1$. 
	For $q> r +1+\gamma -|\alpha|$, the following kernel 
	$$
	(z-\zeta)^{{\alpha}+\beta}{\tilde{G}}_\beta(z,\zeta)K(z,\zeta)
	$$
	can be extended to a function of class $C^{r}$ on $\overline{\mathbb{D}}\times \overline{\mathbb{D}}$. 
	Then, for sufficiently large $q$, we have 
		$$
	s_n(R_{\alpha+\beta, \tilde{G}_\beta}) = O\left( 1/n^{|\alpha|}\right) ,
	$$
	see \cite{BS}.
	On the other hand, by Theorem \ref{TT_beta}, we have
	$$
	s_n\left( M_{g_\beta}T_{{\alpha}+\beta}  \right) 
	\lesssim s_n\left( T_{{\alpha}+\beta}  \right)
	= O\left( 1/n^{|\alpha|}\right) .
	$$
	The result follows from these two estimates and Ky Fan inequalities.
\end{proof}

\begin{proof}[Proof of Theorem \ref{main-theorem}]

Recall that
\begin{equation*}
	\label{eq:main-decomposition-proof}
	H_b
	=
	M_{h_p}H_{ u_p}
	+
	\sum_{|\alpha|\leq p}
	M_{(1-|\cdot|^2)^{p+1-|\alpha|}g_\alpha}
	T_{\tilde\alpha}
	+
	R_p.
\end{equation*}
By Theorem \ref{TT_beta}, we have
\begin{equation*}
	\label{eq:first-remainder}
	s_n\left(
	\sum_{|\alpha|\leq p}
	M_{(1-|\cdot|^2)^{p+1-|\alpha|}}
	g_\alpha T_{\tilde{\alpha}}
	\right)=O(n^{-p-2}\, ).
\end{equation*}
By Lemma \ref{reste}, we have
\begin{equation*}
	\label{eq:R-small}
	s_n(R_p)= O\left( n^{-p-2}\right) .
\end{equation*}
It follows that 
\begin{equation*}
	s_n\left(
	\sum_{|\alpha|\leq p}
	M_{(1-|\cdot|^2)^{p+1-|\alpha|}}
	g_\alpha T_{\tilde{\alpha}}
	+R_p
	\right)=O\left( n^{-p-2}\right).
\end{equation*}
On the other hand, by Theorem \ref{thm:principal-asymptotic}, we have
\begin{equation*}
	\label{eq:multiplication-result}
	s_n\left( M_{h_p}H_{ u_p}\right) 
	\sim
	C_{\gamma,p} \|h_p\|_{L^{1/(p+1)}(\mathbb T)}
	n^{-(p+1)}.
\end{equation*}
Hence
\begin{equation*}
	s_n\left(
	\sum_{|\alpha|\leq p}
	M_{(1-|\cdot|^2)^{p+1-|\alpha|}}
	g_\alpha T_{\tilde\alpha}
	+R_p
	\right)=o \left( s_n \left( M_{h_p}H_{ u_p}\right) \right)  .
\end{equation*}
Therefore, by Lemma \ref{ky-fan}, we get
$$
s_n\left( H_b\right) \sim s_n\left( M_{h_p}H_{ u_p}\right)
\sim
\|h_p\|_{L^{1/(p+1)}(\mathbb T)}
C_{\gamma,p}
n^{-(p+1)}.
$$
This completes the proof of Theorem \ref{main-theorem}.
\end{proof}
\begin{rem}\label{R}
The smoothness assumption in Theorem \ref{main-theorem} can be considerably weakened. Indeed, it suffices to assume that $b\in C^1(\overline{\mathbb{D}})$ and that, 
for some nonnegative integer $p$ 
 $$h(z) := \frac{\overline{\partial}b(z)}{(1-|z|^2)^p}$$ 
 extends continuously  up to $\overline {\mathbb{D}}$ and does not vanish identically on the unit circle. Under these assumptions, the conclusion of Theorem \ref{main-theorem} remains valid with $h$ in place of $h_p$. One can proceed as in \cite{BEMN}. Indeed, $H_bf$ is the solution of minimal $L^2_\gamma-$norm of the equation $\overline{\partial}u(z)= \overline{\partial}b(z) f(z)$. 
 By the standard estimate for the solutions of $\overline{\partial}-$equation, we have
\begin{align*}
\|H_bf\|^2_\gamma & \lesssim \displaystyle \int _\mathbb{D}|\overline{\partial}b(z)|^2|f(z)|^2(1-|z|^2)^2dA_\gamma(z)\\
&\leq \|h\|^2_\infty \displaystyle \int _\mathbb{D}|f(z)|^2(1-|z|^2)^{2p+2}dA_\gamma(z)\\
&\leq \|h\|^2_\infty \|J_pf\|^2_\gamma.
\end{align*}
Here $J_p: A^2_\gamma\to L^2_\gamma$ is the operator defined by $J_pf= (1-|z|^2)^{p+1}f$. The images of monomials  by $J_p$ are orthogonal and 
$$
\frac{\|J_pz^n\|^2_\gamma}{\|z^n\|^2_\gamma} \asymp n^{-2p-2}
$$
Thus 
$$
s_n(J_p) \asymp n^{-p-1}.
$$
The monotonicity principle for eigenvalues yields
\begin{equation}\label{rem}
s_n(H_b)\lesssim \|h\|_\infty n^{-p-1}.
\end{equation}
Since $h$ is continuous on $\overline{\mathbb{D}}$, there exists a sequence of polynomials $(h_j)$ in $z$ and $\bar{z}$ converging uniformly to $h$ on $\overline{\mathbb{D}}$.
For each $j$, let $b_j$ be a polynomial in $z$ and $\bar{z}$ satisfying  
$$\overline{\partial}b_j (z)= (1-|z|^2)^ph_j(z).$$
For all sufficiently large $j$, $p(b_j)= p$. By Theorem  \ref{main-theorem}, we have
$$
s_n(H_{b_j}) \sim C_{\gamma,p}\,\|h_j\|_{L^{1/(p+1)}}n^{-p-1}
$$
By (\ref{rem}), we have
$$
s_n(H_{b}-H_{b_j})\lesssim  \|h-h_j\|_\infty n^{-p-1}.
$$
The desired result follows from the Ky Fan inequalities and the uniform convergence of $h_j$ to $h$.
\end{rem}

\subsection*{Acknowledgements}
The first author was partially supported by the Arab Fund Foundation Fellowship Program, The Distinguished Scholar Award -- File 1092. He also acknowledges the Laboratory of Analysis and Applied Mathematics (LAMA) at Gustave Eiﬀel University for its kind hospitality during the preparation of this paper.\\
\subsection*{AI use declaration}
The authors used ChatGPT to improve the English language, readability, and presentation of the manuscript, including the clarification of certain technical arguments. The mathematical strategy and results are due to the authors, who take full responsibility for the content of the paper.\\


\begin{small}
	\medskip
	\bibliographystyle{plain}
	\bibliography{biblllS}
\end{small}

\end{document}